\documentclass[11pt,a4paper]{article}

\newcommand{\AuthorOne}{Jannis Halbey}
\newcommand{\AffiliationOne}{Zuse Institute Berlin \& TU Berlin}
\newcommand{\EmailOne}{halbey@zib.de}

\newcommand{\AuthorTwo}{Karl Welzel}
\newcommand{\AffiliationTwo}{Zuse Institute Berlin}
\newcommand{\EmailTwo}{welzel@zib.de}

\newcommand{\AuthorThree}{Sebastian Pokutta}
\newcommand{\AffiliationThree}{Zuse Institute Berlin \& TU Berlin}
\newcommand{\EmailThree}{pokutta@zib.de}

\usepackage[T1]{fontenc}
\usepackage[margin=28mm,top=26mm,bottom=28mm,headheight=15pt]{geometry}
\usepackage{amsmath,amsthm,mathtools}
\usepackage{newtxtext,newtxmath}
\usepackage{microtype,booktabs,enumitem}
\usepackage{algorithm,algpseudocode}
\usepackage{tikz}
\usetikzlibrary{arrows.meta,calc}
\usepackage[numbers,sort&compress]{natbib}
\usepackage{fancyhdr,placeins,needspace}
\usepackage{hyperref}
\definecolor{ink}{HTML}{153D56}
\definecolor{sea}{HTML}{006B66}
\definecolor{rust}{HTML}{A33B19}
\hypersetup{colorlinks=true,linkcolor=ink,citecolor=sea,urlcolor=sea,
 pdftitle={Logarithmic Oracle Complexity for Convex Minimization with Linear Oracles},
 pdfauthor={\AuthorOne, \AuthorTwo, \AuthorThree}}
\setlist{leftmargin=*,itemsep=3pt,topsep=5pt}
\newtheorem{theorem}{Theorem}
\newtheorem{lemma}[theorem]{Lemma}
\newtheorem{corollary}[theorem]{Corollary}
\newtheorem{proposition}[theorem]{Proposition}
\theoremstyle{remark}

\newcommand{\R}{\mathbb R}
\newcommand{\B}{\mathbb B}
\newcommand{\A}{\mathcal A}
\newcommand{\OO}{\mathcal O}
\newcommand{\eps}{\varepsilon}
\newcommand{\ip}[2]{\langle #1,#2\rangle}
\newcommand{\norm}[1]{\lVert #1\rVert}
\DeclareMathOperator{\conv}{conv}
\DeclareMathOperator{\vol}{vol}
\DeclareMathOperator{\dist}{dist}
\DeclareMathOperator{\diam}{diam}

\DeclareMathOperator{\LMO}{LMO}
\DeclareMathOperator{\cen}{center}
\DeclareMathOperator*{\argmin}{arg\,min}

\newcommand{\defeq}{\coloneqq}
\newcommand{\PDL}{\textsc{PDL}}
\newcommand{\Thm}[1]{Theorem~\ref{#1}}
\newcommand{\Lem}[1]{Lemma~\ref{#1}}
\newcommand{\Sec}[1]{Section~\ref{#1}}

\newcommand{\AuthorBlock}[3]{%
    \parbox[t]{0.32\linewidth}{\centering
        {\large #1\par}
        \smallskip
        {\small #2\par}
        {\footnotesize\href{mailto:#3}{\expandafter\nolinkurl\expandafter{#3}}\par}%
    }%
}

\begin{document}
\thispagestyle{plain}
\begin{center}
{\LARGE\bfseries Logarithmic Oracle Complexity for Convex Minimization\\[4pt]
with Linear Oracles\par}
\bigskip
\AuthorBlock{\AuthorOne}{\AffiliationOne}{\EmailOne}\hfill
\AuthorBlock{\AuthorTwo}{\AffiliationTwo}{\EmailTwo}\hfill
\AuthorBlock{\AuthorThree}{\AffiliationThree}{\EmailThree}
\end{center}

\begin{abstract}
We study convex minimization over a compact convex set $C$ using an exact linear minimization oracle (LMO) and a first-order oracle.
We present two approaches that certify an $\eps$-optimal feasible point with $O(\log(1/\eps))$ calls to each oracle for fixed dimension, diameter bound and subgradient bound.
Both cover nonsmooth objectives and sets with empty interior.
Our joint ellipsoid approach uses subgradients of a convex Lipschitz extension of the objective on an enclosing ball.
Our main result, Primal-Directional Localization, requires only objective values and bounded subgradients on $C$.
It reuses past LMO answers across centers to construct feasible queries and search for separating directions.
\end{abstract}

\section{Introduction}

We consider
\begin{equation}\label{eq:problem}
    f^\star=\min_{x\in C} f(x),
\end{equation}
where $C\subset\R^d$ is nonempty, compact and convex, and $f:C\to\R$ is convex and Lipschitz continuous.
We are given $x_0\in C$ and an exact linear minimization oracle (LMO) that returns a minimizer of any linear function over $C$.
At any feasible point a first-order oracle returns the value of $f$ and a bounded subgradient.

The Frank--Wolfe method, also known as the conditional gradient method \cite{FW56,LP66,Jaggi13}, uses the gradient of a smooth objective as the LMO direction.
A step toward the minimizer returned by the LMO keeps the next iterate feasible.
We study whether the freedom to choose arbitrary LMO directions allows us to certify an $\eps$-optimal point with logarithmically many calls to each oracle in fixed dimension, even for nonsmooth objectives.

Cutting-plane methods suggest how to achieve this rate \cite{Levin65,Newman65,NY83}.
A cut through the centroid of a search region removes a constant fraction of its volume \cite{Grunbaum60}.
At a feasible centroid, a subgradient supplies such a cut. At an infeasible centroid we need a separating direction.
Gr\"otschel, Lov\'asz and Schrijver \cite{GLS81,GLS88} established polynomial-time reductions between linear optimization and separation under suitable assumptions on the representation and geometry of the set.
Here the cost of finding a separator matters at every iteration.
One LMO call tests a proposed direction, but a failed test leaves the feasibility of the centroid unresolved.

Let $D$ bound the diameter of $C$, let $G$ bound the norms of the returned subgradients, and take $0<\eps<DG$.
We present two approaches to certifying an $\eps$-optimal feasible point.
For fixed $d,D,G$, both use $O(\log(1/\eps))$ calls to each oracle and return a point $\widehat x\in C$ with a computable bound $\Delta$ satisfying
\[
    f(\widehat x)-f^\star\le\Delta\le\eps .
\]
Our joint ellipsoid approach (\Thm{thm:ext}) combines variable splitting, ellipsoid accuracy certificates and primal recovery.
It assumes that $G$ is known and that we can query subgradients of a convex $G$-Lipschitz extension of $f$ on the interior of an enclosing ball.
Our main result, Primal-Directional Localization (\PDL{}, \Thm{thm:main}), requires first-order access only on $C$.
Both guarantees cover sets with empty interior. Such a set has zero ambient volume, so even preserving all of $C$ would give no positive lower bound on the volume of a search region.

The two approaches differ in when they form feasible mixtures.
In \Sec{sec:benchmark}, a single ellipsoid localizes a primal variable and a Lagrange multiplier jointly.
The extension lets us query a subgradient even when the primal component of the center lies outside $C$.
At the end, a backward pass gives the weights for a convex combination of LMO answers and certifies its accuracy.

In \Sec{sec:method}, \PDL{} forms a feasible point \emph{before} each objective query by combining past LMO answers and the starting point $x_0$.
It builds on the separation-or-decomposition procedure of Hazan et al.~\cite[Theorem~5.1, extended version]{HazanEtAl18}.
At a given center, their procedure finds a separating direction or a nearby feasible mixture with an LMO bound logarithmic in the inverse tolerance for fixed dimension and radius.
Combining this guarantee with the center-of-gravity method gives an $O(\log^2(1/\eps))$ LMO bound for our offline problem (Proposition~\ref{prop:fresh}).
One logarithm counts the centers and the other bounds the work at each center.

\PDL{} keeps all LMO answers and updates the constraints they impose on directions whenever the center moves.
As the primal region shrinks, its geometry limits how much these constraints can change.
This lets us bound the total number of LMO calls across all searches and remove one logarithmic factor.

Table~\ref{tab:comparison} compares the external oracle counts.
The joint ellipsoid approach recovers the mixture and its certificate by linear algebra.
\PDL{} uses a second-order cone program to test for a suitable mixture, a linear program to certify accuracy, and center computations in both search regions.
The bounds exclude these internal computations.

The Lean~4 source code for our formal proofs of the oracle bounds in Theorems~\ref{thm:ext} and~\ref{thm:main} is available in the \href{https://lemmata.iol.berlin/abs/2612.00044}{Lemmata Repository}~\cite{HWP26Lemmata}.

\begin{table}[!htb]
\centering\small
\caption{Oracle bounds for certified feasible output. The restarted search is our offline application of Hazan et al.~\cite{HazanEtAl18}. The last column shows where first-order queries are allowed.}\label{tab:comparison}
\renewcommand{\arraystretch}{1.2}
\begin{tabular*}{\linewidth}{@{\extracolsep{\fill}}lccc@{}}
\toprule
Approach & LMO calls & First-order calls & Domain\\
\midrule
Joint ellipsoid, \Thm{thm:ext} & $O(d^2\log(2DG/\eps))$ & $O(d^2\log(2DG/\eps))$ & Enclosing ball\\
Restarted search, Proposition~\ref{prop:fresh} & $O(d^2\log^2(2DG/\eps))$ & $O(d\log(2DG/\eps))$ & $C$\\
\PDL{}, \Thm{thm:main} & $O(d^2\log(2d)\log(2dDG/\eps))$ & $O(d\log(2dDG/\eps))$ & $C$\\
\bottomrule
\end{tabular*}
\end{table}
\FloatBarrier

\subsection{Related work}\label{sec:related}

For smooth convex objectives with a fixed curvature bound, classical Frank--Wolfe reaches an $\eps$-optimal point in $O(1/\eps)$ iterations with suitable step sizes \cite[Theorem~1]{Jaggi13}.
Linear rates for away-step, pairwise and fully corrective variants on polytopes depend on objective curvature and polytope geometry \cite{LJ15}.
For nonsmooth objectives, MOLES \cite[Theorem~2]{ThekumparampilEtAl20} achieves dimension-independent $O(\eps^{-2})$ bounds on both oracle counts for fixed problem scales, with first-order access on an enclosing ball.
The dependence on $d$ in our bounds is important when comparing with lower bounds.
Lan's nonsmooth bound \cite[Theorem~2]{Lan13} contains a minimum with the dimension, and the hard instances of Grimmer and Liu \cite{GL26} use dimensions growing with the call budget.
Pokutta \cite{PokuttaSmooth26} highlights the fixed-dimensional regime and distinguishes arbitrary LMO directions from gradients evaluated on the current hull.

Several dual approaches obtain a simpler search space by assuming additional access to the objective.
Cox, Juditsky and Nemirovski \cite[Section~4]{CJN14} obtain logarithmic accuracy dependence with an accessible Fenchel representation.
Agrawal et al.~\cite[proof of Lemma~17, extended version]{ADL16} assume one can solve the optimization problem defining the conjugate.

For multiclass metrics, Narasimhan et al.~\cite[Algorithm~3 and Theorem~14]{NarasimhanEtAl24} localize a multiplier with logarithmically many LMO calls.
Each productive step minimizes $\psi(\xi)-\ip{\lambda_t}{\xi}$ over the simplex $\Delta_d$, and a final optimization determines the mixture.
For general convex Lipschitz objectives, one such subproblem can be as hard as the original problem.
Applied to \eqref{eq:problem} with $C=\Delta_d$ and $\psi=f$, their approach starts at $\lambda_0=0$, so the first subproblem is exactly \eqref{eq:problem}.
In \Sec{sec:benchmark}, joint localization replaces this inner minimization by one subgradient query.

In \Sec{sec:benchmark}, we use the variable splitting of Asgari and Neely \cite[Section~2.1]{AN26} to obtain a saddle-point problem over two balls.
We apply the ellipsoid accuracy certificates of Nemirovski, Onn and Rothblum \cite{NOR10} to this problem and use the recovery principle of Cox, Juditsky and Nemirovski \cite{CJN17} to bound the objective gap of a convex combination of LMO answers.
This argument also covers nonsmooth objectives.
Juditsky and Nemirovski \cite[Sections~3.2--3.3 and Theorem~1]{JN16} represent monotone operators through an antimonotone dual operator $\Psi$ evaluated with one LMO call.
For continuously differentiable extensions, our saddle operator corresponds to $-\Psi$ in their notation.
Their analysis treats variational inequalities with a continuous auxiliary operator.

Asgari and Neely \cite[Section~5]{AN24} ask about feasible subgradient queries in a more general setting with functional constraints.
Their set-constrained treatment \cite{AN26} considers global subgradient access with an ordinary LMO and feasible queries with a local linear optimization oracle under strong convexity.

To separate a proposed point from a set, Ioannou et al.~\cite{IoannouEtAl06} use an optimization oracle to search over candidate normals.
Garber \cite[Lemma~3.1]{Garber17} uses an ellipsoid to obtain a separator or an approximate decomposition with an extended approximation oracle.
Hazan et al.~\cite{HazanEtAl18} also give a procedure that retains direction cuts as the test point moves under a condition on the cone of directions.
\Sec{sec:method} explains why this condition fails for arbitrary directions and compares both procedures of Hazan et al.\ with \PDL{}.
For the stopping certificate, \PDL{} combines affine lower models of the objective, as in Kelley's method \cite{Kelley60}, with supporting halfspaces from every LMO call.

\subsection{Preliminaries}\label{sec:model}

Throughout, $d\ge1$, $\B$ denotes the closed Euclidean unit ball in the relevant dimension, $\norm{\cdot}$ the Euclidean norm and $\vol$ Lebesgue volume. Logarithms are natural unless indicated otherwise. We are given $x_0\in C$ and a bound $D>0$ on the diameter of $C$. Fix a uniform subgradient bound $G>0$. The two external oracles for \eqref{eq:problem} are as follows.
\begin{itemize}
\item For every $p\in\R^d$, an exact LMO returns any $s\in\argmin_{a\in C}\ip{p}{a}$. We call such an answer an atom.
\item For every $x\in C$, a first-order oracle returns $f(x)$ and any supporting subgradient $g$ satisfying
\begin{equation}\label{eq:fo}
   f(y)\ge f(x)+\ip{g}{y-x}\quad(y\in C),\qquad \norm{g}\le G .
\end{equation}
\end{itemize}
The bound applies to the returned subgradients, which matters on the boundary of $C$ where other supporting subgradients can have arbitrarily large norm.
Applying \eqref{eq:fo} in both directions gives $G$-Lipschitz continuity on $C$.
The oracles may resolve ties and choose subgradients differently at each call.

We count external oracle calls in exact arithmetic.
Throughout, logarithmic dependence on accuracy refers to fixed $d,D,G$.
Individual calls need not improve the best point found so far.
The restriction $0<\eps<DG$ discards the case where $x_0$ already has the required guarantee from the diameter bound alone.
If $D$ is unavailable, $2d$ coordinate LMO calls give a bounding box whose diagonal length bounds the diameter of $C$.

\section{Logarithmic complexity with an extension oracle}\label{sec:benchmark}

We want to use the ellipsoid method to localize a point $z$ at which to query the objective.
An ellipsoid center can lie outside $C$, so we work on the enclosing ball $Y=x_0+D\B$.
For this section, suppose that $G$ is known and that a subgradient oracle for a convex $G$-Lipschitz extension $\widetilde f$ of $f$ is available throughout the interior of $Y$.

We can test membership in the interior of $Y$ by comparing $\norm{z-x_0}$ with $D$.
If $\norm{z-x_0}\ge D$, the halfspace $\ip{z-x_0}{y-z}\le0$ contains every $y\in Y$ by Cauchy--Schwarz.
This gives a cut through $z$ even at the boundary of the ball.
Inside the ball, we still need to account for the original constraint $z\in C$.
We introduce a second variable so that a single linear minimization over $C$ suffices for each objective query.

\subsection{A saddle-point reformulation over two Euclidean balls}

Following the variable splitting of Asgari and Neely \cite[Section~2.1]{AN26}, let $z\in Y$ be the point at which we query the objective and let $s\in C$ carry the feasibility constraint.
The original problem is equivalent to minimizing $\widetilde f(z)$ subject to $z=s$.
Introducing a multiplier $p$ for this equality makes the dependence on $s$ linear.
For fixed $z$,
\begin{equation}\label{eq:split}
  \sup_{p\in\R^d}\min_{s\in C}\ip p{s-z}
    =\begin{cases}
       0 & \text{if } z\in C,\\
       +\infty & \text{otherwise}.
     \end{cases}
\end{equation}
Indeed, for $z\in C$ the choices $s=z$ and $p=0$ give matching bounds.
Otherwise we can scale a strict separating direction arbitrarily.

We will localize $z$ and the multiplier $p$ jointly in one ellipsoid, so we also need a bounded search region for $p$.
Moving $z$ away from a feasible point can improve $\widetilde f$ by at most $G$ times the distance moved.
This suggests restricting $p$ to $P_G=G\B$ and considering
\begin{equation}\label{eq:saddle}
    \min_{z\in Y}\ \max_{p\in P_G}
    \underbrace{\left[\widetilde f(z)+\min_{s\in C}\ip p{s-z}\right]}_{\Phi(z,p)} .
\end{equation}
\begin{proposition}\label{prop:penalty}
    Problems \eqref{eq:problem} and \eqref{eq:saddle} have the same optimal value. More precisely,
    \[
    \max_{p\in P_G}\Phi(z,p)=\widetilde f(z)+G\dist(z,C)
    \quad(z\in Y),\qquad
    \min_{z\in Y}\max_{p\in P_G}\Phi(z,p)=f^\star .
    \]
\end{proposition}
\begin{proof}
    For fixed $z$, the coupling is affine in each variable and both $C$ and $P_G$ are compact and convex. By minimax,
    \[
        \max_{p\in P_G}\min_{s\in C}\ip p{s-z}
        =\min_{s\in C}\max_{p\in P_G}\ip p{s-z}
        =\min_{s\in C}G\norm{s-z}.
    \]
    For each $s\in C$, Lipschitz continuity gives $\widetilde f(z)+G\norm{s-z}\ge f(s)$, with equality at $z=s$. Minimizing over $z$ and $s$ proves the claim.
\end{proof}

The penalty preserves the optimal value, but a minimizer of the penalized objective can still be infeasible.
For $C=[0,1]$, $Y=[-1,1]$ and $\widetilde f(z)=z$ with $G=1$, the penalty exactly cancels the improvement in $\widetilde f$ on $[-1,0]$.
Every point in this interval minimizes the penalized objective, yet only $0$ belongs to $C$.

\subsection{Ellipsoid localization and certified primal recovery}

We now have a saddle-point problem on the two balls $Y$ and $P_G$.
Either ball supplies a radial cut when the corresponding component of the center lies outside its interior.
For a center in the interior of $Y\times P_G$, we construct a cut from the convexity of $\Phi$ in $z$ and its concavity in $p$.
In \eqref{eq:saddle}, $C$ enters $\Phi$ only through $m(p)=\min_{s\in C}\ip p s$.
One LMO answer $s(p)$ is a supergradient of this concave function, since
\[
    m(q)\le\ip q{s(p)}=m(p)+\ip{s(p)}{q-p}.
\]
Thus one subgradient $g(z)\in\partial\widetilde f(z)$ and one LMO answer give the saddle operator
\[
    F(z,p)\defeq\bigl(g(z)-p,\,z-s(p)\bigr)
    \in\partial_z\Phi(z,p)\times\partial_p[-\Phi(z,p)] .
\]
The second component uses the negative supergradient because we maximize over $p$.
For any saddle point $(z^\star,p^\star)$, convexity and concavity give
\[
 \ip{F(z,p)}{(z-z^\star,p-p^\star)}
 \ge \Phi(z,p^\star)-\Phi(z^\star,p)\ge0 .
\]
We can therefore cut through $(z,p)$ with normal $F(z,p)$ and retain every saddle point.

Start from an ellipsoid $Q_1$ enclosing $Y\times P_G$.
At each center $(z_t,p_t)$ in the interior of the product we make a \emph{productive} cut with normal $e_t=F(z_t,p_t)$ and store $s_t=s(p_t)$.
Write $g_t=g(z_t)$ and let $I$ index these steps.
At any other center we take a separation cut from one of the balls, with normal $e_t$ and no oracle calls.

After the ellipsoid iterations, we need to recover a feasible $\eps$-optimal solution.
As the example after Proposition~\ref{prop:penalty} illustrates, even optimal primal coordinates can lie outside $C$.
We therefore average the atoms $s_t$ and use the cuts to certify the accuracy of this average.

The slack of $(y,q)$ in cut $t$ is $\ip{e_t}{(z_t-y,p_t-q)}$.
For a vector of nonnegative weights $\omega=(\omega_1,\ldots,\omega_T)$ with $\sum_{t\in I}\omega_t=1$, define the residual as the largest weighted sum of slacks on the initial ellipsoid,
\begin{equation}\label{eq:ellres}
    \mathcal R_T(\omega)=\max_{(y,q)\in Q_1}\sum_{t=1}^T\omega_t\ip{e_t}{(z_t-y,p_t-q)}.
\end{equation}
The mixture uses only the weights of productive steps.
The key is that maximizing over $q$ in the residual also controls the distance between the averages of $z_t$ and $s_t$.
The following proposition specializes the recovery principle of Cox, Juditsky and Nemirovski \cite[Proposition~2.2]{CJN17}.
\begin{proposition}\label{prop:recovery}
    For any productive queries, valid separation cuts and nonnegative weights $\omega$ normalized over the productive steps,
    the weighted average $\bar s = \sum_{t\in I}\omega_t s_t$ belongs to $C$ and satisfies
    \[
        f(\bar s)-f^\star \le \mathcal R_T(\omega).
    \]
\end{proposition}
\begin{proof}
    Feasibility follows from convexity of $C$ and the normalization of the productive weights.
    We first restrict the maximum in \eqref{eq:ellres} to $Y\times P_G$.
    On this product every separation cut has nonnegative slack, so we can drop the separation terms and substitute the saddle operator for the remaining normals $e_t$.
    \begin{align*}
        \mathcal R_T(\omega)
        &\ge\max_{(y,q)\in Y\times P_G}\sum_{t=1}^T\omega_t\ip{e_t}{(z_t-y,p_t-q)} \\
        &\ge\max_{(y,q)\in Y\times P_G}\sum_{t\in I}\omega_t
        \left[\ip{g_t-p_t}{z_t-y}+\ip{z_t-s_t}{p_t-q}\right].
    \end{align*}
    Take $y=x^\star\in\argmin_{x\in C}f(x)$ and write $\bar z = \sum_{t\in I}\omega_t z_t$.
    The terms $\ip{p_t}{z_t}$ cancel, leaving
    \begin{align*}
     \mathcal R_T(\omega)
     &\ge\sum_{t\in I}\omega_t\left[\ip{g_t}{z_t-x^\star}+\ip{p_t}{x^\star-s_t}\right]
         +\max_{q\in P_G}\ip q{\bar s-\bar z}\\
     &=\sum_{t\in I}\omega_t\left[\ip{g_t}{z_t-x^\star}+\ip{p_t}{x^\star-s_t}\right]+G\norm{\bar s-\bar z}.
    \end{align*}
    The subgradient inequality gives $\ip{g_t}{z_t-x^\star}\ge\widetilde f(z_t)-f^\star$, and LMO optimality gives $\ip{p_t}{x^\star-s_t}\ge0$.
    Jensen's inequality and Lipschitz continuity now give
    \begin{equation}\label{eq:extrecovery}
     f(\bar s)-f^\star
     \le\widetilde f(\bar z)+G\norm{\bar s-\bar z}-f^\star
     \le\mathcal R_T(\omega) .
    \end{equation}
\end{proof}

Proposition~\ref{prop:recovery} reduces the problem to finding weights with small residual.
The ellipsoid method of Nemirovski, Onn and Rothblum \cite{NOR10} constructs such weights by tracing a direction of large relative contraction back through the cuts.

\Needspace{10\baselineskip}
\begin{theorem}\label{thm:ext}
Under the assumptions of \Sec{sec:model}, suppose that $G$ is known and that a subgradient oracle for a convex $G$-Lipschitz extension $\widetilde f$ of $f$ is available throughout $\operatorname{int}Y$.
Then a convex combination $\bar s$ of LMO answers and a computable certificate $\Delta$ satisfying
\[
 f(\bar s)-f^\star\le\Delta\le\eps
\]
can be obtained using at most
\[
    T=\left\lceil 4d(2d+1)\log\frac{512DG}{\eps}\right\rceil
    =O\!\left(d^2\log\frac{2DG}{\eps}\right)
\]
calls to each oracle.
\end{theorem}
\begin{proof}
We apply the ellipsoid method with accuracy certificates \cite[Algorithms~4.1 and~4.2, Section~4.1.1]{NOR10} to the saddle operator $F$ of \eqref{eq:saddle}.
To make the ratio of outer to inner radius independent of $D$ and $G$, we scale both balls to unit radius.
Write $w=(u,v)$ and set
\[
 \Psi(w)=(x_0+Du,Gv)=(z,p),\qquad
 \widehat F(w)=\bigl(D(g(z)-p),\,G(z-s(p))\bigr).
\]
The normalized domain $X=\B^d\times\B^d$ has dimension $n=2d$ and inradius $r=1$.
We start from the ball $\widehat Q_1=R\B^{2d}$ with $R=\sqrt2$, so $Q_1=\Psi(\widehat Q_1)$ encloses $Y\times P_G$.

Let $w_t$ be the center at step $t$, so $\Psi(w_t)=(z_t,p_t)$.
At each productive step we evaluate $\widehat F(w_t)$ and store the atom $s_t$, reusing previous oracle answers at repeated queries.
All other steps use only the radial separation tests.
For either type of cut, a normal $e_t=(a_t,b_t)$ in the original coordinates becomes $\widehat e_t=(Da_t,Gb_t)$ in the normalized coordinates.
Thus for every $w\in\widehat Q_1$,
\[
 \ip{\widehat e_t}{w_t-w}=\ip{e_t}{\Psi(w_t)-\Psi(w)} .
\]
In particular, the certificate residual on $\widehat Q_1$ equals $\mathcal R_T(\omega)$ in \eqref{eq:ellres}.
If $\widehat F(w_t)=0$, unit weight on this step gives residual zero.
By Proposition~\ref{prop:recovery} we can then stop with $\bar s=s_t$ and $\Delta=0$.

For a full run, we bound the variation of $\widehat F$ on $X$.
At every interior query, Lipschitz continuity gives $\norm{g(z)}\le G$.
Since $\norm p\le G$ and $z,s(p)\in Y$, both components of $\widehat F(w)$ have norm at most $2DG$.
Each component of $w'-w$ has norm at most two for $w,w'\in X$, whence
\[
 \operatorname{Var}_X(\widehat F)
 =\sup_{w\in\operatorname{int}X,\,w'\in X}\ip{\widehat F(w)}{w'-w}
 \le 8DG .
\]
Our choice of $T$ gives $\exp(T/(2n(n+1)))\ge512DG/\eps>32R^2/r^2$.
After $T$ steps we run the backward pass on the stored cuts.
By \cite[Theorem~4.1(iii), equations~(35)--(36)]{NOR10}, this yields nonnegative weights with $\sum_{t\in I}\omega_t=1$ and
\[
 \mathcal R_T(\omega)
 \le \frac{32R^2}{r^2}\operatorname{Var}_X(\widehat F)
       \exp\!\left(-\frac{T}{2n(n+1)}\right)
 \le 512DG\exp\!\left(-\frac{T}{4d(2d+1)}\right)\le\eps .
\]
We return $\bar s=\sum_{t\in I}\omega_t s_t$ and $\Delta=\mathcal R_T(\omega)$.
The residual is computable from the stored cuts by maximizing an affine function over $\widehat Q_1$.
Proposition~\ref{prop:recovery} gives $f(\bar s)-f^\star\le\Delta$.
Only productive steps use the external oracles, at most once each per step.
\end{proof}

The dimension and radii in the bound come from the two balls, so $C$ may have empty interior.
The method does, however, require subgradients at points in $\operatorname{int}Y$ that may lie outside $C$.

\subsection{The extended first-order oracle}

A convex $G$-Lipschitz extension always exists.
For example,
\[
    \widetilde f(z)=\min_{x\in C}\bigl[f(x)+G\norm{z-x}\bigr]
\]
is convex by joint convexity, is $G$-Lipschitz by the triangle inequality and agrees with $f$ on $C$.
But evaluating this formula already involves another convex minimization over $C$.

Even a simple objective formula can fail on the enclosing ball.
In regularized D-optimal design, $C$ is the convex hull of positive semidefinite information matrices $M_i\in\R^{k\times k}$, and for $\lambda>0$,
\[
    f(M)=-\log\det(\lambda I+M),\qquad \nabla f(M)=-(\lambda I+M)^{-1}.
\]
An LMO selects a matrix of minimum linear score.
On $C$, $\lambda I+M\succeq\lambda I$ gives $\norm{\nabla f(M)}_F\le\sqrt{k}/\lambda$.
Yet for $M_1=\operatorname{diag}(1,0)$, $M_2=\operatorname{diag}(0,1)$, $x_0=M_1$ and $0<\lambda<1$, the matrix $\operatorname{diag}(1,-\lambda)$ lies strictly inside the enclosing Frobenius ball of radius $D=\sqrt2$.
There the shifted matrix is singular and the formula for $f$ is undefined.

Since each productive step already supplies a feasible atom $s_t$, one might try to query a subgradient at $s_t$ in place of $z_t$.
The proof of \eqref{eq:extrecovery}, however, needs a supporting plane at $z_t$.
Even if we have a subgradient $g_t$ of the extension at $s_t$, its affine model can underestimate $\widetilde f(z_t)$ by
\[
  E_t=\widetilde f(z_t)-\bigl(f(s_t)+\ip{g_t}{z_t-s_t}\bigr)\ge0 .
\]
With $e_t=(g_t-p_t,z_t-s_t)$, the same argument now gives only
$f(\bar s)-f^\star\le\mathcal R_T(\omega)+\sum_{t\in I}\omega_t E_t$.
Linear minimization gives no control over how close $s_t$ is to $z_t$, so a small residual alone does not give the desired error bound in this argument.
In \Sec{sec:method}, we construct a feasible point close to the current center before querying a subgradient. The point can combine several LMO answers.

\section{Two-region localization with feasible queries}\label{sec:method}

We now assume only the two oracles of \Sec{sec:model}.
The center $z$ of a search region $X$ may lie outside $C$.
We can still cut $X$ by separating $z$ from $C$ or by querying a subgradient at a nearby feasible point.
We first bound the cost of solving this problem independently at each center.
Then we show how \PDL{} (Algorithm~\ref{alg:d3}) reuses LMO answers across centers.

For a full-dimensional compact convex body $K$, write $\cen(K)$ for any point of $K$ at which every closed halfspace through that point contains at least a fraction $\beta$ of its volume.
We call $\beta$ the guaranteed halfspace depth.
A cut through $\cen(K)$ then removes at least this fraction, whichever side we keep.
The centroid provides $\beta=1/e$ by Gr\"unbaum's inequality \cite{Grunbaum60}.
We allow any center routine with prescribed depth $0<\beta\le1/2$.
We will apply this definition to full-dimensional search regions even when $C$ has empty interior.

\subsection{The separation-or-decomposition approach}\label{sec:restart}

Hazan et al.~\cite[Theorem~5.1, extended version]{HazanEtAl18} give a separation-or-decomposition oracle for a single point $z$.
It either separates $z$ from $C$ or expresses a nearby feasible point as a convex combination of LMO answers.
For offline minimization, we apply this oracle afresh at each centroid.
The key observation is that we can cut through the centroid even when we evaluate the objective elsewhere.
If such a cut discards a minimizer, the corresponding query is already nearly optimal.

\Needspace{10\baselineskip}
\begin{proposition}\label{prop:fresh}
Under the assumptions of \Sec{sec:model}, suppose that $G$ is known.
Then an evaluated convex combination $\widehat x$ of LMO answers and a computable certificate
\[
    f(\widehat x)-f^\star\le\Delta\le\eps
\]
can be obtained using at most $T$ feasible first-order calls and $kT$ LMO calls, where
\[
 T=\left\lceil e\,d\log\frac{8DG}{\eps}\right\rceil,\qquad
 k=\left\lceil 5d\log\frac{32DG}{\eps}\right\rceil .
\]
\end{proposition}
\begin{proof}
Start with $X_0=x_0+2D\B$ and set $\xi=\eps/(4G)$.
For $t=1,\ldots,T$, apply the separation-or-decomposition oracle of Hazan et al.~\cite[Algorithm~3 and Theorem~5.1, extended version]{HazanEtAl18} at the centroid $z_t$ of $X_{t-1}$ with tolerance $\xi$.
After translation by $-x_0$, both $C$ and $z_t$ lie in a ball of radius $R=2D$.
Take both comparison sets to be the translated feasible set and the direction cone to be $\R^d$.
An exact LMO then suffices, and the correction term in the decomposition vanishes because the dual cone is $\{0\}$.
Thus at most $\lceil 5d\log(4R/\xi)\rceil=k$ LMO calls give one of the following two outcomes in the original coordinates.

\begin{itemize}
\item A unit vector $p_t$ satisfies $\ip{p_t}{a-z_t}\ge\xi$ for all $a\in C$.
Retain the halfspace $\ip{p_t}{y-z_t}\ge0$.
\item A convex combination $x_t$ of LMO answers satisfies $\norm{x_t-z_t}\le3\xi$.
Query $f(x_t)$ and $g_t$ at $x_t$.
If $g_t=0$, return $x_t$ with $\Delta=0$ by \eqref{eq:fo}.
Otherwise retain the halfspace $\ip{g_t}{y-z_t}\le0$.
\end{itemize}

The direction search can run out of directions before its $k$th call.
To avoid taking the centroid of a set of zero volume, we use the following stopping rule.
After each failed separation test, let $H$ be the convex hull of the LMO answers in the current search and let $x$ be the closest point of $H$ to $z_t$.
If $\norm{x-z_t}\le\xi$, return $x_t=x$ from the search.
This gives the second outcome with error at most $\xi$ and costs no additional oracle calls.

Otherwise the remaining directions form the set
\[
 \{q\in\B:\ip q{a-z_t}\ge\xi\ \text{for every }a\in H\},
\]
since each failed test adds one such inequality and the inequalities extend to convex combinations.
For $p=(x-z_t)/\norm{x-z_t}$, the projection inequality $\ip{x-z_t}{a-x}\ge0$ gives
\[
 \ip p{a-z_t}\ge\norm{x-z_t}>\xi\qquad(a\in H).
\]
Scaling $p$ by any factor in $(\xi/\norm{x-z_t},1)$ makes its norm strictly less than one while keeping all the finitely many atom inequalities strict.
The remaining set therefore contains an open ball whenever another centroid is needed.

Intersecting $X_{t-1}$ with the retained halfspace gives $X_t$.
Each cut passes through the centroid, so after $T$ cuts Gr\"unbaum's inequality gives
\[
 \vol(X_T)\le(1-1/e)^T(2D)^d\vol(\B)
 < e^{-T/e}(2D)^d\vol(\B)\le \xi^d\vol(\B).
\]
Fix a minimizer $x^\star$.
The ball $x^\star+\xi\B$ lies in $X_0$ since $\norm{x^\star-x_0}\le D$ and $\xi<D$.
Every separating halfspace contains this ball by the margin $\xi$.
By the volume bound, some objective cut must therefore exclude a point $y$ of the ball.
At that step $\ip{g_t}{y-z_t}>0$ and $\norm{y-x^\star}\le\xi$, so
\begin{align*}
 f(x_t)-f^\star
 &\le \ip{g_t}{x_t-x^\star}\\
 &= \ip{g_t}{x_t-z_t}+\ip{g_t}{z_t-y}+\ip{g_t}{y-x^\star}\\
 &\le \ip{g_t}{x_t-z_t}+\xi\norm{g_t}.
\end{align*}
Thus the set $I$ of objective query indices is nonempty.
We need not identify the cut that excluded $y$.
Taking $\widehat x$ to be the best evaluated point gives
\[
 f(\widehat x)-f^\star
 \le \Delta\defeq\max_{t\in I}\bigl(\ip{g_t}{x_t-z_t}+\xi\norm{g_t}\bigr)
 \le 4G\xi=\eps .
\]
Each of the $T$ searches uses at most one first-order call and at most $k$ LMO calls.
\end{proof}

The two logarithms in the LMO bound come from the number of centroids and the cost of a fresh direction search at each centroid.
The proof uses $G$ and $\eps$ to fix the tolerance of every search in advance.

\subsection{Primal-Directional Localization}\label{sec:local}

In the direction search of Proposition~\ref{prop:fresh}, each LMO answer $a$ imposes a necessary condition $\ip q{a-z}\ge\xi$ on a separating direction $q$.
A direction $q$ ruled out at $z$ can become a valid separator at $z'$ because $\ip q{a-z'}=\ip q{a-z}-\ip q{z'-z}$.
The projection procedure of Hazan et al.~\cite[Definition~2.4, Algorithm~2 and Lemma~3.5, conference version]{HazanEtAl18} retains old cuts under a cone condition that ensures $\ip q{z'-z}\ge0$ for every admissible $q$.
This condition requires $q^{\mathsf T}M^{-1}q'\ge0$ for all cone directions $q,q'$ and every $M$ in the convex hull of the Hessians of the regularizer. On $\R^d$, taking $q'=-q\ne0$ violates this inequality for every positive definite $M$.

\PDL{} keeps the atoms and recomputes their inequalities at the new center.
Although the sign of the change depends on $q$, both centers lie in the old region $X$, so
\[
  |\ip q{z'-z}|\le w_X(q):=\max_{y\in X}\ip q y-\min_{y\in X}\ip q y .
\]

\PDL{} also uses the width to control the shift of an objective cut.
We now want to retain every minimizer without prescribing a target accuracy in advance.
For a subgradient $g$ at a feasible query $x$, \eqref{eq:fo} gives
\begin{equation}\label{eq:offset}
    \ip g{x^\star-z}\le\ip g{x-z}
\end{equation}
for every minimizer $x^\star$.
If the right-hand side is positive, we shift the cutting plane away from $z$ and measure the shift relative to the width of $X$ in the gradient direction.

Algorithm~\ref{alg:d3} uses $\alpha=\beta/(2d^2)$ and makes one external call per iteration.
After $t$ iterations, $X_t$ contains all minimizers, $z_t$ is its center, and $\A_t$ contains $x_0$ and all LMO answers so far.
The hull $\conv\A_t$ lies in $C$, even though some of its atoms may lie outside $X_t$.
We start with
\[
 X_0=x_0+[-2D,2D]^d,\qquad z_0=\cen(X_0),\qquad \A_0=\{x_0\},\qquad \delta_0=D .
\]
The scale $\delta_t$ sets a lower bound on the width used in the test below.
We index quantities carried between iterations and write $x,g,p,s$ for the queries and answers within a single iteration.

We need to choose $x$ before we know which subgradient the oracle will return.
To control the offset in \eqref{eq:offset} in every direction at once, define
\begin{align}
 W_t(q)&=\max\{w_{X_t}(q),\delta_t\norm q\},\label{eq:width}\\
 S_t&=\conv\big((X_t-X_t)\cup\delta_t\B\big),\qquad
 \max_{v\in S_t}\ip q v=W_t(q).\label{eq:body}
\end{align}
The identity follows because the support function of $X_t-X_t$ is the width of $X_t$.
Without the term $\delta_t\norm q$, a single narrow direction could force us to approximate $z_t$ very accurately before making any first-order query.
The scale $\delta_t$ lets us defer this work until a subgradient actually points in such a direction.

The test in line~\ref{ln:test} of Algorithm~\ref{alg:d3} asks whether $z_t+\alpha S_t$ intersects $\conv\A_t$.
An intersection supplies a feasible query $x$.
If the sets are disjoint, a separating hyperplane supplies a direction $\widetilde p$.
The two possible witnesses are
\begin{align}
 &x\in \conv\A_t,\qquad x-z_t\in\alpha S_t, \label{eq:near}\\
 &W_t(\widetilde p)\le1,\qquad \min_{a\in\A_t}\ip{\widetilde p}{a-z_t}\ge\alpha .\label{eq:far}
\end{align}
Either witness suffices if both exist.

Restarting the search of \Sec{sec:restart} means collecting a new set of atoms for each test point.
\PDL{} first tests the entire archive, including atoms obtained at earlier centers.
The second-order cone program in Appendix~\ref{app:test} uses only stored data.
With $n$ archived points and $m$ inequalities describing $X_t$, it has $n+3d+2$ scalar variables, two copies of the $m$ inequalities, and one second-order cone constraint, in addition to the linear coupling and sign constraints.
Its size grows as we collect atoms and cut the primal region.

The witness returned by the intersection test determines which oracle to call.
For $x$ satisfying \eqref{eq:near}, query $f(x)$ and $g$.
If $g=0$, return $x$ with zero error.
Otherwise let $u=g/\norm g$ and $\eta=\ip u{x-z_t}$.
By \eqref{eq:body}, $|\eta|\le\alpha W_t(u)$.
If $\eta\le\alpha w_{X_t}(u)$, apply the primal cut
\begin{equation}\label{eq:objcut}
     X_{t+1}=X_t\cap\{y:\ip u{y-z_t}\le\max(0,\eta)\}.
\end{equation}
The maximum keeps $z_t$ on the retained side, and \eqref{eq:offset} keeps every minimizer there.
If $\eta>\alpha w_{X_t}(u)$, then $w_{X_t}(u)<\delta_t$ and the allowed offset came from the width floor in \eqref{eq:width}.
We set $\delta_{t+1}=\delta_t/2$ and keep the same center, tightening the next test in narrow directions.

If the test returns a direction $\widetilde p$ satisfying \eqref{eq:far}, we know that it separates $z_t$ from the archive.
We relax the required margin from $\alpha$ to $\alpha/2$ and search the region
\begin{equation}\label{eq:P}
 P_t=\{q:W_t(q)\le1,\ \ip q{a-z_t}\ge\alpha/2\ \text{for all }a\in\A_t\}.
\end{equation}
The relaxation gives $P_t$ positive volume even when the directions attaining the full margin form a set of volume zero (see the proof of \Lem{lem:amort}).
It leaves open whether an unseen point of $C$ violates the relaxed inequality.
We query $p=\cen(P_t)$ so that even a failed test removes a constant fraction of this volume.
Querying $\widetilde p$ itself would give no such guarantee.

Let $s=\LMO_C(p)$ and add $s$ to $\A_t$ to form $\A_{t+1}$.
If $\ip p{s-z_t}\ge\alpha/2$, LMO optimality gives the same inequality for every point of $C$.
We can therefore make a central primal cut
\begin{equation}\label{eq:supcut}
      X_{t+1}=X_t\cap\{y:\ip p{y-z_t}\ge0\}.
\end{equation}
Otherwise, $s$ rules out the queried direction $p$.
Keeping $X_t,z_t,\delta_t$ fixed, we make the directional cut
\begin{equation}\label{eq:dircut}
      P_{t+1}=P_t\cap\{q:\ip q{s-z_t}\ge\alpha/2\}.
\end{equation}
This intersection is exactly \eqref{eq:P} with the enlarged archive.
After a primal cut we compute a new center.
Whenever $X_t$ or $\delta_t$ changes, line~\ref{ln:rebuild} recomputes all the inequalities in \eqref{eq:P}.
The algorithm only needs a center of $P_t$ when \eqref{eq:far} holds.

%

The cuts tell us where to query next.
To decide when to stop, we use the same oracle answers to bound $f^\star$ from both sides.
Let $\mathcal F_t$ and $\mathcal L_t$ index the first-order records $(x_i,f_i,g_i)$ and LMO records $(p_j,s_j)$ available after $t$ iterations, respectively.
The initial evaluation at $x_0$ gives $\mathcal F_0=\{0\}$ and $\mathcal L_0=\varnothing$.
Write $U_t=\min_{i\in\mathcal F_t}f_i$ and let $\widehat x_t$ attain this value.
Every LMO call, even one leading to \eqref{eq:dircut}, gives a halfspace containing $C$.
Intersecting these halfspaces gives an outer region $\OO_t$ that, unlike $X_t$, retains every feasible point.
Define
\begin{align}
 \OO_t &= (x_0+[-D,D]^d)\cap\bigcap_{j\in\mathcal L_t}\{y:\ip{p_j}{y-s_j}\ge0\},\label{eq:outer}\\
 B_t &= \max\left\{ f_0-D\norm{g_0},\
     \min_{y\in\OO_t}\max_{i\in\mathcal F_t}\{f_i+\ip{g_i}{y-x_i}\}\right\},
 \qquad \Delta_t=U_t-B_t .\label{eq:cert}
\end{align}
The first lower bound follows from \eqref{eq:fo} and $\diam C\le D$.
The second minimizes the maximum of the affine lower models over a compact set containing every minimizer.
It is a linear program in $d+1$ variables with one epigraph variable.
As records accumulate, $B_t$ is nondecreasing and $U_t$ is nonincreasing. Hence
\[
 f(\widehat x_t)-f^\star\le\Delta_t,\qquad \Delta_{t+1}\le\Delta_t .
\]
A zero subgradient makes its affine model constant and closes the gap immediately.
Otherwise line~\ref{ln:cert} updates the certificate after each call, including repeated queries.

\begin{algorithm}[!htb]
\caption{\PDL{} --- two-region localization with feasible first-order queries}\label{alg:d3}
\small
\begin{algorithmic}[1]
\Require $x_0\in C$, $D>0$, depth $\beta$, oracles as in \Sec{sec:model}, tolerance $\eps$
\State $t\gets0$, \quad $\alpha\gets\beta/(2d^2)$, \quad $\delta_0\gets D$, \quad $\A_0\gets\{x_0\}$
\State $X_0\gets x_0+[-2D,2D]^d$, \quad $z_0\gets\cen(X_0)$. Form $P_0$ by \eqref{eq:P}.
\State Record $(x_0,f_0,g_0)$ from a first-order call and compute $(\widehat x_0,\Delta_0)$ by \eqref{eq:cert}.
\While{$\Delta_t>\eps$}
   \State Using the archive, find one of the following witnesses\label{ln:test}
   \Statex \hspace{\algorithmicindent}\quad a mixture $x\in\conv\A_t$ with $x-z_t\in\alpha S_t$, or
   \Statex \hspace{\algorithmicindent}\quad a direction $\widetilde p$ with $W_t(\widetilde p)\le1$ and $\ip{\widetilde p}{a-z_t}\ge\alpha$ for every $a\in\A_t$.
   \If{the witness is a mixture $x$}
      \State Query and record $(x,f(x),g)$. If $g=0$, \Return $(x,0)$.
      \State $\A_{t+1}\gets\A_t$, \quad $u\gets g/\norm g$, \quad $\eta\gets\ip u{x-z_t}$
      \If{$\eta\le\alpha w_{X_t}(u)$}
          \State $X_{t+1}\gets X_t\cap\{y:\ip u{y-z_t}\le\max(0,\eta)\}$ \Comment{Objective cut}
          \State $z_{t+1}\gets\cen(X_{t+1})$, \quad $\delta_{t+1}\gets\delta_t$
      \Else
          \State $(X_{t+1},z_{t+1})\gets(X_t,z_t)$, \quad $\delta_{t+1}\gets\delta_t/2$ \Comment{Refine the scale}
      \EndIf
   \Else
      \State $p\gets\cen(P_t)$, \quad $s\gets\LMO_C(p)$. Record $(p,s)$.
      \State $\A_{t+1}\gets\A_t\cup\{s\}$, \quad $\delta_{t+1}\gets\delta_t$
      \If{$\ip p{s-z_t}\ge\alpha/2$}
          \State $X_{t+1}\gets X_t\cap\{y:\ip p{y-z_t}\ge0\}$, \quad $z_{t+1}\gets\cen(X_{t+1})$ \Comment{Support cut}
      \Else
          \State $(X_{t+1},z_{t+1})\gets(X_t,z_t)$
          \State $P_{t+1}\gets P_t\cap\{q:\ip q{s-z_t}\ge\alpha/2\}$ \Comment{Directional cut}
      \EndIf
   \EndIf
   \If{a primal cut was made or the scale was halved}
      \State $P_{t+1}\gets\{q:W_{t+1}(q)\le1,\ \ip q{a-z_{t+1}}\ge\alpha/2\ \forall a\in\A_{t+1}\}$ \Comment{Rebuild}\label{ln:rebuild}
   \EndIf
   \State $t\gets t+1$. Compute $(\widehat x_t,\Delta_t)$ from the records using \eqref{eq:cert}.\label{ln:cert}
\EndWhile
\State \Return $(\widehat x_t,\Delta_t)$
\end{algorithmic}
\end{algorithm}

\FloatBarrier

\begin{theorem}\label{thm:main}
Under the assumptions of \Sec{sec:model}, Algorithm~\ref{alg:d3} with centers of depth $\beta$ (for instance, centroids with $\beta=1/e$) returns an evaluated convex combination $\widehat x$ of $x_0$ and LMO answers, with a computable certificate $f(\widehat x)-f^\star\le\Delta\le\eps$.
For constant $\beta$, it uses at most
\begin{equation}\label{eq:counts}
 O\!\left(d^2\log(2d)\log\frac{2dDG}{\eps}\right)\ \text{LMO calls}
 \qquad\text{and}\qquad
 O\!\left(d\log\frac{2dDG}{\eps}\right)\ \text{feasible first-order calls}.
\end{equation}
The query rule is independent of $G$ and $\eps$.
\end{theorem}

Appendix~\ref{app:main} gives a detailed proof of \Thm{thm:main}.

To our knowledge, \PDL{} is the first method to certify an $\eps$-optimal point over an arbitrary nonempty compact convex set using only $O(\log(1/\eps))$ calls to an exact LMO and $O(\log(1/\eps))$ feasible first-order queries under the assumptions of \Sec{sec:model}.
These bounds hold for fixed $d,D,G$ and all admissible oracle responses.
The algorithm needs no prior knowledge of $G$.
Only the stopping test uses $\eps$, so a run can resume at a smaller tolerance.

The linear convergence result of Lacoste-Julien and Jaggi \cite[Theorem~1]{LJ15} for Frank--Wolfe variants assumes a smooth, strongly convex objective on a polytope.
\Thm{thm:main} requires neither smoothness nor strong convexity of $f$.
The set $C$ need not be polyhedral and may have empty interior.
The logarithmic bound comes from the decrease in volume of the search regions, even when individual calls leave the best objective value unchanged.

For nonsmooth objectives, Cox, Juditsky and Nemirovski \cite[Section~4]{CJN14} derive a logarithmic bound using an accessible Fenchel representation.
In the multiclass setting, the logarithmic LMO bound of Narasimhan et al.~\cite[Algorithm~3 and Theorem~14]{NarasimhanEtAl24} does not count the cost of minimizing a linearly perturbed objective over a simplex at each productive step.
\PDL{} needs only the value and a bounded subgradient of $f$ at each feasible query.
Its internal optimization problems use stored oracle answers.

The oracle counts in \Thm{thm:main} exclude the archive test, the certificate LP and both center computations.
Computing an exact centroid is \#P-hard in variable dimension \cite{Rademacher07}.
Any center of constant halfspace depth suffices, but \Thm{thm:main} gives no logarithmic running-time guarantee.
\FloatBarrier

\section{Conclusion}

In fixed dimension, a linear minimization oracle and a feasible first-order oracle suffice to certify an $\eps$-optimal point with logarithmically many calls to each.
The two approaches differ in how they use LMO answers.
With an extension oracle, the ellipsoid cuts determine a single mixture of LMO answers at the end of the run.
With first-order access confined to $C$, \PDL{} builds mixtures throughout the run.
Measuring their displacement in units of the primal width also limits how much a change of center can alter the search for separating directions.

Table~\ref{tab:comparison} shows the trade-off in dimension.
Compared with the joint ellipsoid approach, \PDL{} reduces the first-order bound from quadratic to linear in $d$ up to logarithmic factors, while its LMO bound carries an extra $\log(2d)$ factor.

\section*{AI use statement}

Generative AI tools assisted to search the literature, explore algorithmic ideas and develop the proofs.
It also assisted us in formalizing the oracle bounds in Lean~4 and in drafting and revising the manuscript.
All claims have been independently verified by the authors. 
We take full responsibility for the mathematical claims, the exposition and the accompanying Lean code.

\section*{Acknowledgments}

Funded by the Deutsche Forschungsgemeinschaft (DFG, German Research Foundation) under
Germany’s Excellence Strategy – The Berlin Mathematics Research Center MATH+ (EXC-2046/2, project ID: 390685689).
The authors declare no competing interests.

\begingroup
\small\raggedright
\setlength{\bibsep}{3.5pt plus 0.5pt minus 0.5pt}
\bibliographystyle{unsrturl}
\bibliography{references}
\endgroup

\clearpage
\appendix

\section{Proof of \Thm{thm:main}}\label{app:main}

After initialization, each first-order call ends the algorithm, cuts $X_t$ or halves $\delta_t$.
Several LMO calls can add atoms to the archive while leaving both $X_t$ and $\delta_t$ unchanged.
We therefore count the calls in two steps.
First we bound how often the primal region can shrink and the scale can halve while the certificate gap is still large.
Then we bound the total cost of searching for directions between these changes.

\subsection{Computing the archive witnesses}\label{app:test}

We begin by discussing the witness test at the start of each iteration in Algorithm~\ref{alg:d3}.
First, we show that at least one of the two tests in \eqref{eq:near} and \eqref{eq:far} has a witness
and then show how to compute these witnesses by solving a second-order cone program approximately.

\begin{lemma}\label{lem:test}
    At every state $t$ of Algorithm~\ref{alg:d3}, at least one of \eqref{eq:near} and \eqref{eq:far} has a witness.
\end{lemma}
\begin{proof}
    We consider the translated hull $H_t=\conv\A_t-z_t$.
    If $H_t$ meets $\alpha S_t$, adding $z_t$ to a point of intersection gives the mixture in \eqref{eq:near}.
    Otherwise the two compact convex sets are strictly separable.
    Orient the separating normal $p\ne0$ so that $H_t$ lies on the side of larger values.
    Then
    \[
        \min_{a\in\A_t}\ip p{a-z_t}
        =\min_{v\in H_t}\ip p v
        >\max_{v\in\alpha S_t}\ip p v
        =\alpha W_t(p).
    \]
    The first equality uses linearity on convex combinations, and the last uses \eqref{eq:body}.
    Since $W_t(p)\ge\delta_t\norm p>0$, dividing by $W_t(p)$ gives a direction
    $\widetilde p=p/W_t(p)$ with $W_t(\widetilde p)=1$ and margin greater than $\alpha$, as required in \eqref{eq:far}.
\end{proof}

\paragraph{Finding a mixture.}
To implement the test, find the smallest scale $\lambda_\star\ge0$ at which $H_t=\conv\A_t-z_t$ meets $\lambda_\star S_t$.
This scale is finite because $S_t$ contains $\delta_t\B$, and compactness ensures that the first contact is attained.
Write $X_t=\{y:Fy\le h\}$ using the initial box and the recorded primal cuts, and let $V$ have the atoms of $\A_t$ as columns.
Then every point $x \in H_t$ has the form $x = Vw + z_t$ for some $w \in \R^d$ with $w \ge 0$ and $\norm w \le 1$.
Furtheremore, every $x \in \lambda_\star S_t$ has the form $x = y_+ - y_- + v$ with $F y_\pm \leq \lambda_\star h$ and $v \in \lambda_\star \delta_t\B$.
We compute $\lambda_\star$ by the second-order cone program
\begin{align}\label{eq:socp}
    \min\quad &\lambda_1+\lambda_2 \notag\\
    \text{subject to}\quad & Vw-z_t=y_+-y_-+v,\qquad {\bf1}^{\mathsf T}w=1,\quad w\ge0,\\
    & Fy_\pm\le\lambda_1 h,\qquad \norm v\le\delta_t\lambda_2,\qquad
    \lambda_1,\lambda_2\ge0. \notag
\end{align}
The left side of the first constraint ranges over $H_t$.
On the right, $y_+$ and $y_-$ range independently over $\lambda_1 X_t$.
For $\lambda_1>0$ this follows by division.
For $\lambda_1=0$, a nonzero solution of $Fy\le0$ would give an unbounded ray in $X_t$ starting at $z_t$.

At total cost $\lambda>0$, dividing the right side by $\lambda$ gives a convex combination of a point in $X_t-X_t$ and a point in $\delta_t\B$, with weights $\lambda_1/\lambda$ and $\lambda_2/\lambda$.
Conversely, every point in $S_t$ has this form since the two sets in \eqref{eq:body} are convex.
At cost zero the right side is zero.
Thus the program has value $\lambda_\star$, and any feasible solution of cost at most $\alpha$ gives the query $x=Vw$ in \eqref{eq:near}.

\paragraph{Finding a direction.}
The dual problem maximizes the margin $m$ against the archive,
\begin{equation}\label{eq:archive-dual}
    \max_{p,m}\ \{m: W_t(p)\le1,\quad m\le\ip p{a-z_t}\ \text{for every }a\in\A_t\}.
\end{equation}
To see why its value is $\lambda_\star$, take $v\in H_t\cap\lambda_\star S_t$.
Every feasible pair satisfies
\[
 m\le\min_{a\in\A_t}\ip p{a-z_t}\le\ip p v
 \le\max_{u\in\lambda_\star S_t}\ip p u
 =\lambda_\star W_t(p)\le\lambda_\star .
\]
Conversely, if $\lambda_\star>0$, the sets $H_t$ and $\lambda S_t$ are disjoint for every $0\le\lambda<\lambda_\star$.
The normalization in the proof of \Lem{lem:test}, with $\lambda$ in place of $\alpha$, gives a feasible margin greater than $\lambda$.
Letting $\lambda$ increase to $\lambda_\star$ shows that the supremum is at least $\lambda_\star$.
The maximum is attained since $\{p:W_t(p)\le1\}$ is compact and the minimum of the finitely many margins is continuous.
When $\lambda_\star=0$, the pair $(p,m)=(0,0)$ attains the upper bound directly.
In particular, if $\lambda_\star>\alpha$, an optimal direction satisfies \eqref{eq:far}.

One can also write \eqref{eq:archive-dual} as a cone program using the same stored data.
The constraint $W_t(p)\le1$ requires $\delta_t\norm p\le1$ and $w_{X_t}(p)\le1$.
The width is the sum of the maxima of $\ip p y$ and $\ip{-p}y$ over $X_t$.
Dualizing these two linear programs gives the equivalent width constraint
\[
 F^{\mathsf T}u_+=p,\qquad F^{\mathsf T}u_-=-p,\qquad
 u_\pm\ge0,\qquad h^{\mathsf T}(u_++u_-)\le1 .
\]

\paragraph{Inexact archive tests.}
Suppose feasible solutions of \eqref{eq:socp} and \eqref{eq:archive-dual} have cost $\lambda$ and margin $m$ with $\lambda-m\le\alpha/4$.
If $\lambda\le\alpha$, we can use $Vw$ as before.
Otherwise $m\ge\lambda-\alpha/4>3\alpha/4$.
In this variant we accept the smaller margin for the witness and still query a center of $P_t$ with the original threshold $\alpha/2$.
The spare margin suffices for the volume comparison in \eqref{eq:homothety}, as we verify below.

\subsection{Depth and primal progress}

We begin with a geometric bound on the fraction of $X_t$ that can lie between two parallel hyperplanes.
We measure their separation relative to the width of $X_t$ in the normal direction.
For $p\ne0$, $\ell\in\R$ and $\theta\in[0,1]$, define the slab of relative width $\theta$ by
\[
    S_{p, \ell} (\theta) \defeq \{y:\ell\le\ip p y\le\ell+\theta w_{X_t}(p)\}.
\]

\begin{lemma}\label{lem:slab}
    Let $X_t$ have positive volume.
    For $p\ne0$, $\ell \in \R$ and $\theta \in [0,1]$, we have
    \[
        \vol(S_{p, \ell} (\theta) \cap X_t) \le d\theta \vol(X_t).
    \]
\end{lemma}
\begin{proof}
    Write $S=S_{p,\ell}(\theta)$ and set
    \[
        m=\min_{x\in X_t}\ip p x,\qquad
        h(y)=\frac{\ip p y-m}{w_{X_t}(p)}.
    \]
    The coordinate $h$ measures position along $p$ on a scale from zero to one in $X_t$.
    In this coordinate,
    \[
        h(X_t)=[0,1],\qquad
        h(S)=\left[\frac{\ell-m}{w_{X_t}(p)},\frac{\ell-m}{w_{X_t}(p)}+\theta\right].
    \]
    If necessary, slide the interval $h(S)$ into $[0,1]$ until it just fits.
    The resulting interval $[a,a+\theta]$ still contains $h(y)$ for every $y\in S\cap X_t$.
    The cases $\theta=0$ and $\theta=1$ are immediate.

    To bound the volume of $S\cap X_t$ from above, we show that at least a fraction
    $(1-\theta)^d$ of $X_t$ lies outside $S$.
    Choose $y_0,y_1\in X_t$ with $h(y_0)=0$ and $h(y_1)=1$.
    For $i=0,1$, the contraction toward $y_i$ by a factor $1-\theta$ satisfies
    \[
        T_i(y)=(1-\theta)y+\theta y_i,\qquad
        h(T_i(y))=(1-\theta)h(y)+\theta i.
    \]
    We choose the splitting level $c=a/(1-\theta)\in[0,1]$ so that $T_0$ sends
    level $c$ to $a$ and $T_1$ sends it to $a+\theta$.
    The two parts
    \[
        A=\{y\in X_t:h(y)<c\},\qquad B=\{y\in X_t:h(y)>c\}
    \]
    have total volume $\vol(A)+\vol(B)=\vol(X_t)$.
    Contracting $A$ toward $y_0$ and $B$ toward $y_1$ gives
    \[
    \begin{aligned}
        y\in A &\quad\Longrightarrow\quad h(T_0(y))<(1-\theta)c=a,\\
        y\in B &\quad\Longrightarrow\quad h(T_1(y))>(1-\theta)c+\theta=a+\theta.
    \end{aligned}
    \]
    Both images stay inside $X_t$ by convexity.
    They are therefore disjoint subsets of $X_t\setminus S$, though they need not fill it.
    Each contraction scales lengths by $1-\theta$ in every direction and hence
    $d$-dimensional volume by $(1-\theta)^d$. Thus
    \[
    \begin{aligned}
        \vol(X_t\setminus S)
        &\ge \vol(T_0(A))+\vol(T_1(B))\\
        &=(1-\theta)^d\bigl(\vol(A)+\vol(B)\bigr)\\
        &=(1-\theta)^d\vol(X_t).
    \end{aligned}
    \]
    Subtracting this lower bound from the total volume gives
    \[
        \vol(S\cap X_t)
        =\vol(X_t)-\vol(X_t\setminus S)
        \le \bigl[1-(1-\theta)^d\bigr]\vol(X_t)
        \le d\theta\vol(X_t),
    \]
    where the last step uses Bernoulli's inequality.
\end{proof}

We now turn to cuts through the center $z_t$ of $X_t$.
For $\vol(X_t)>0$, the halfspace depth guarantee of \Sec{sec:method} is equivalent to
\begin{equation}\label{eq:central-cut}
    \beta
    \le \frac{\vol\bigl(X_t\cap\{y:\ip v{y-z_t}\ge0\}\bigr)}{\vol(X_t)}
    \le 1-\beta
    \qquad (v\in\R^d\setminus\{0\}).
\end{equation}
The lower bound is the definition of depth at least $\beta$.
Applying it to $-v$ gives the upper bound, since the cutting plane has zero volume.
For example, Gr\"unbaum's inequality \cite{Grunbaum60} gives
$\beta=(d/(d+1))^d\ge e^{-1}$ for the centroid.

An objective cut may shift the cutting plane away from $z_t$.
We use \Lem{lem:slab} first to bound the extra volume retained by this shift
and then to bound the width of the retained region in every direction.

\begin{corollary}\label{cor:primal-cut}
    Let $X_t$ have positive volume and let $z_t$ have depth at least $\beta$ in $X_t$.
    If Algorithm~\ref{alg:d3} makes either primal cut \eqref{eq:objcut} or \eqref{eq:supcut},
    then
    \begin{equation}\label{eq:widthsurvive}
        \beta\le\frac{\vol(X_{t+1})}{\vol(X_t)}\le1-\frac{\beta}{2},
        \qquad
        w_{X_{t+1}}(q)\ge\frac{\beta}{d}w_{X_t}(q)\quad(q\in\R^d).
    \end{equation}
\end{corollary}
\begin{proof}
    For the support cut \eqref{eq:supcut}, the volume bounds follow directly from
    \eqref{eq:central-cut} with $v=p$, since $1-\beta\le1-\beta/2$.

    For the objective cut \eqref{eq:objcut}, compare $X_{t+1}$ with the region
    \[
        Y=X_t\cap\{y:\ip u{y-z_t}\le0\}
    \]
    that a central cut with the same normal would retain. By \eqref{eq:central-cut}
    with $v=-u$, we have $\beta\le\vol(Y)/\vol(X_t)\le1-\beta$.
    The algorithm moves the threshold from zero to $b=\max(0,\eta)$.
    Since $b\ge0$, we have $Y\subseteq X_{t+1}$, so the lower bound $\beta$ still holds.
    For the upper bound, the test for making the cut gives $b\le\alpha w_{X_t}(u)$.
    The central plane has equation $\ip u y=\ip u{z_t}$, so
    \[
        X_{t+1}\setminus Y
        =\{y\in X_t:0<\ip u{y-z_t}\le b\}
        \subseteq S_{u,\ip u{z_t}}(\alpha)\cap X_t.
    \]
    This slab has relative width $\alpha$. By \Lem{lem:slab}, the shift therefore adds
    at most $d\alpha\vol(X_t)$ to the volume of $Y$.
    Combining this with the central cut bound and $\alpha=\beta/(2d^2)$ gives
    \[
        \frac{\vol(X_{t+1})}{\vol(X_t)}
        =\frac{\vol(Y)+\vol(X_{t+1}\setminus Y)}{\vol(X_t)}
        \le 1-\beta+d\alpha
        =1-\beta+\frac{\beta}{2d}
        \le 1-\frac{\beta}{2}.
    \]
    Next we consider the width retained by a primal cut.
    Fix any direction $q\ne0$, independently of the cut normal.
    We now enclose all of $X_{t+1}$ in the narrowest slab perpendicular to $q$.
    Set
    \[
        \ell=\min_{y\in X_{t+1}}\ip q y,\qquad
        \theta=\frac{w_{X_{t+1}}(q)}{w_{X_t}(q)}.
    \]
    Since $X_{t+1}\subseteq X_t$, we have $\theta\in[0,1]$.
    By the definition of width, every $y\in X_{t+1}$ satisfies
    \[
        \ell\le\ip q y\le\ell+w_{X_{t+1}}(q)=\ell+\theta w_{X_t}(q).
    \]
    Thus $X_{t+1}\subseteq S_{q,\ell}(\theta)\cap X_t$.
    The volume lower bound just proved and \Lem{lem:slab} now give
    \[
        \beta\le\frac{\vol(X_{t+1})}{\vol(X_t)}
        \le\frac{\vol(S_{q,\ell}(\theta)\cap X_t)}{\vol(X_t)}
        \le d\theta.
    \]
    Hence $\theta\ge\beta/d$, or equivalently
    $w_{X_{t+1}}(q)\ge(\beta/d)w_{X_t}(q)$.
    For $q=0$ both widths vanish.
\end{proof}

By Corollary~\ref{cor:primal-cut}, each primal cut removes at least a fraction $\beta/2$ of the remaining volume.
To bound the number of cuts, we also need a lower bound on the volume that remains.
Keeping a minimizer in $X_t$ gives no such bound, and even $C$ may have volume zero.
The key is that the certificate at time $T$ uses the records of \emph{all} earlier queries.
As long as $\Delta_T>0$, these records allow us to fit the same ball inside every $X_t$ up to time $T$.

\begin{lemma}\label{lem:primal}
    Suppose Algorithm~\ref{alg:d3} has completed $T$ iterations with $\Delta_T>0$.
    Put $r=\Delta_T/(4G)$ and let $y_\circ$ solve the minimization in \eqref{eq:cert} at time $T$.
    Then for every $0\le t\le T$,
    \[
        \delta_t\ge r,\qquad y_\circ+(\alpha r/2)\B\subseteq X_t.
    \]
\end{lemma}
\begin{proof}
    Fix $T$ and the point $y_\circ$ from the certificate at time $T$.
    We first show what the gap $\Delta_T$ tells us about each earlier first-order query.
    At $y_\circ$, the maximum of the recorded affine models equals the minimum
    in \eqref{eq:cert}, which is at most $B_T$. On the other hand, $U_T$ is
    the smallest recorded function value. Thus for every $i\in\mathcal F_T$,
    \[
        f_i+\ip{g_i}{y_\circ-x_i}\le B_T,\qquad f_i\ge U_T.
    \]
    Subtracting the model value from $f_i$ gives
    \[
        \ip{g_i}{x_i-y_\circ}\ge f_i-B_T\ge U_T-B_T=\Delta_T>0.
    \]
    In particular, $g_i\ne0$. Since $\norm{g_i}\le G$, the separation between
    $x_i$ and $y_\circ$ in the unit subgradient direction satisfies
    \begin{equation}\label{eq:slack}
        \left\langle\frac{g_i}{\norm{g_i}},x_i-y_\circ\right\rangle
        \ge\frac{\Delta_T}{\norm{g_i}}\ge\frac{\Delta_T}{G}=4r.
    \end{equation}

    Set $\rho=\alpha r/2$. We prove $\delta_t\ge r$ and
    $y_\circ+\rho\B\subseteq X_t$ together by induction on $t$.
    To check the initial state, recall that the first evaluation at $x_0$
    gives $U_T\le f_0$ and $B_T\ge f_0-D\norm{g_0}$.
    Hence $\Delta_T\le D\norm{g_0}\le DG$, so $r\le D/4$ and $\delta_0=D\ge r$.
    By \eqref{eq:outer}, $y_\circ\in\OO_T\subseteq x_0+[-D,D]^d$.
    This leaves a distance of at least $D$ to each face of $X_0=x_0+[-2D,2D]^d$.
    Since $\alpha\le1$, we have $\rho\le D$, so the entire ball lies in $X_0$.

    Suppose both claims hold at time $t<T$. A primal cut leaves $\delta_t$
    unchanged, so we only have to check that the new halfspace contains the ball.
    Take any $y=y_\circ+h$ with $\norm h\le\rho$.
    By Cauchy--Schwarz, replacing $y_\circ$ by $y$ changes the inner product
    with a normal $v$ by at most $\rho\norm v$.

    For an objective cut \eqref{eq:objcut}, let $x$ be the query point,
    $u=g/\norm g$ and $\eta=\ip u{x-z_t}$.
    By \eqref{eq:slack}, the center of the ball satisfies
    \[
        \ip u{y_\circ-z_t}
        =\eta-\ip u{x-y_\circ}\le\eta-4r.
    \]
    Since $\norm u=1$ and $\rho\le4r$, every point of the ball satisfies
    \[
        \ip u{y-z_t}\le\eta-4r+\rho\le\eta\le\max(0,\eta).
    \]
    For a support cut \eqref{eq:supcut}, the LMO record $(p,s)$ adds the
    halfspace $\{y:\ip p{y-s}\ge0\}$ to the intersection in \eqref{eq:outer}.
    Since $y_\circ\in\OO_T$, we have $\ip p{y_\circ-s}\ge0$.
    The test for making the cut gives $\ip p{s-z_t}\ge\alpha/2$. Hence
    \[
        \ip p{y_\circ-z_t}=\ip p{y_\circ-s}+\ip p{s-z_t}\ge\alpha/2.
    \]
    Here $p$ need not be a unit vector. Since $p\in P_t$, the width constraint
    in \eqref{eq:P} and the induction hypothesis give
    \[
        r\norm p\le\delta_t\norm p\le W_t(p)\le1.
    \]
    Thus moving from $y_\circ$ to $y$ uses at most $\rho\norm p\le\alpha/2$
    of the available slack, and
    \[
        \ip p{y-z_t}\ge\alpha/2-\rho\norm p\ge0.
    \]
    Hence, $y \in X_{t+1}$ and thus $y_\circ + \rho \B \subseteq X_{t+1}$.

    If the algorithm halves the scale, $X_{t+1}=X_t$ and we only need to show
    that $\delta_t/2\ge r$. The objective cut test failed, but the query $x$
    still satisfies $x-z_t\in\alpha S_t$ by \eqref{eq:near}.
    With $u=g/\norm g$ and $\eta=\ip u{x-z_t}$, \eqref{eq:body} gives
    \[
        \alpha w_{X_t}(u)<\eta\le\alpha W_t(u)
        =\alpha\max\{w_{X_t}(u),\delta_t\}.
    \]
    The strict inequality rules out $w_{X_t}(u)$ as the maximum.
    Thus $w_{X_t}(u)<\delta_t$ and $\eta\le\alpha\delta_t$.
    By the induction hypothesis, $y_\circ$ belongs to $X_t$ along with $z_t$.
    Their separation in direction $u$ is therefore at most $w_{X_t}(u)$.
    Splitting $x-y_\circ$ at $z_t$ and using \eqref{eq:slack} yields
    \[
    \begin{aligned}
        4r &\le \ip u{x-y_\circ}
           =\eta+\ip u{z_t-y_\circ}\\
           &\le\alpha\delta_t+w_{X_t}(u)
           <(1+\alpha)\delta_t\le2\delta_t.
    \end{aligned}
    \]
    Hence $\delta_{t+1}=\delta_t/2>r$.
    A directional cut leaves both $X_t$ and $\delta_t$ unchanged.
    This completes the induction.
\end{proof}

We can now count the two types of updates separately. Each primal cut reduces
the volume of $X_t$, while each scale halving reduces $\delta_t$.
\Lem{lem:primal} gives a lower bound on both quantities in terms of the same gap $\Delta_T$.

\begin{corollary}\label{cor:primal-counts}
    Suppose Algorithm~\ref{alg:d3} has completed $T$ iterations with $\Delta_T>0$.
    Set $r=\Delta_T/(4G)$ and let $J$ and $H_\delta$ count the primal cuts
    and scale halvings, respectively, in these iterations. Then
    \begin{equation}\label{eq:J}
        J\le\frac{d\log(4D\sqrt d/(\alpha r))}{-\log(1-\beta/2)},
        \qquad H_\delta\le\log_2(D/r).
    \end{equation}
\end{corollary}
\begin{proof}
    Each primal cut retains at most a fraction $1-\beta/2$ of the current
    volume by Corollary~\ref{cor:primal-cut}. All other updates leave $X_t$
    unchanged. Since the initial box $X_0$ lies in $x_0+2D\sqrt d\,\B$, we have
    \[
        \vol(X_T)\le(1-\beta/2)^J\vol(X_0)
        \le(1-\beta/2)^J(2D\sqrt d)^d\vol(\B).
    \]
    By \Lem{lem:primal}, $X_T$ still contains a ball of radius $\alpha r/2$,
    so $\vol(X_T)\ge(\alpha r/2)^d\vol(\B)$.
    Comparing the two bounds and dividing by $(2D\sqrt d)^d\vol(\B)$ gives
    \[
        \left(\frac{\alpha r}{4D\sqrt d}\right)^d
        \le (1-\beta/2)^J.
    \]
    Taking logarithms and using $-\log(1-\beta/2)>0$ gives the first bound.

    The scale $\delta_t$ starts at $D$ and changes only when it is halved.
    Thus \Lem{lem:primal} gives $r\le\delta_T=D\,2^{-H_\delta}$ and taking logarithms gives the second bound.
\end{proof}

\subsection{The cost of direction searches across blocks}

A failed support test can empty $P_{t+1}$, however a later change of center can make many directions available again.
To compare successive searches, we keep the width constraint of $P_t$
in \eqref{eq:P} and relax the required margin from $\alpha/2$ to $-1$.
This gives the auxiliary region
\begin{equation}\label{eq:Q}
    Q_t=\{q:W_t(q)\le1,\ \ip q{a-z_t}\ge-1\text{ for all }a\in\A_t\}.
\end{equation}
At $q=0$ all these inequalities hold strictly, so $Q_t$ contains a ball
around the origin even when $P_t$ is empty.

Consider the first $T$ completed iterations of Algorithm~\ref{alg:d3}.
We index each iteration by its starting state $t$, so it takes the algorithm
from state $t$ to state $t+1$. The last state $T$ contributes no call to this count.
We start a new block immediately after each primal cut or scale halving.
With $J$ primal cuts and $H_\delta$ scale halvings, the states $0,\ldots,T$
therefore form $k=1+J+H_\delta$ consecutive blocks
\[
    \mathcal I_i=\{\underline t_i,\ldots,\overline t_i\},\qquad
    \underline t_1=0,\quad
    \underline t_{i+1}=\overline t_i+1\quad(i<k),\quad
    \overline t_k=T.
\]
Throughout $\mathcal I_i$ the region $X_t$, the center $z_t$ and the scale
$\delta_t$ stay fixed. Every iteration with $\underline t_i\le t<\overline t_i$
makes a directional cut, which only updates the archive $\A_t$ and the LMO search region $P_t$.
For $i<k$, the iteration starting at $\overline t_i$
triggers the rebuild that leads to the first state of the next block.

Let $n_i$ count the LMO calls made from states in $\mathcal I_i$.
Each directional cut accounts for one call. The last state of the block
contributes another LMO call exactly when it triggers a support cut. Thus
\[
    n_i=\overline t_i-\underline t_i+
    \begin{cases}
        1 & \text{if a support cut is made at }\overline t_i,\\
        0 & \text{otherwise}.
    \end{cases}
\]
If $n_i>0$, these calls occur consecutively at
$\underline t_i,\ldots,\underline t_i+n_i-1$.
If the first iteration of a block makes an objective cut or halves the
scale, the block consists of a single state and $n_i=0$.
The same holds for the final block if $\mathcal I_k=\{T\}$.

Within a block the archive only grows. For $\underline t_i\le t<\overline t_i$,
the new atom $a$ adds one constraint to each search region, giving
\[
    P_{t+1}\subsetneq P_t,\qquad
    Q_{t+1}=Q_t\cap\{q:\ip q{a-z_t}\ge-1\}\subseteq Q_t.
\]
The first inclusion is strict because the failed support test excludes
the queried direction $p=\cen(P_t)$ from $P_{t+1}$.
The second can be an equality. For example, if $a\in X_t$, then every
$q\in Q_t$ already satisfies $\ip q{a-z_t}\ge-w_{X_t}(q)\ge-1$.
Thus $Q_{\overline t_i}\subseteq Q_t\subseteq Q_{\underline t_i}$ for every
$t\in\mathcal I_i$, including both endpoints.

At a block boundary the width constraint or the center may change, so $Q_t$
can grow again. We first bound this growth for each type of rebuild.

\begin{lemma}\label{lem:rebuild}
    For each $1\le i<k$, the transition from block $i$ to block $i+1$ satisfies
    \begin{equation}\label{eq:growth}
        \begin{aligned}
            Q_{\overline t_i}\subseteq Q_{\underline t_{i+1}}
                &\subseteq 2Q_{\overline t_i}
                &&\text{at a scale halving},\\
            Q_{\underline t_{i+1}}
                &\subseteq (1+d/\beta)Q_{\overline t_i}
                &&\text{at a primal cut}.
        \end{aligned}
    \end{equation}
\end{lemma}
\begin{proof}
    Write $t=\overline t_i$, so $t+1=\underline t_{i+1}$.
    To prove $Q_{t+1}\subseteq cQ_t$ for $c>0$, take any $q\in Q_{t+1}$.
    We need to check that $q/c$ satisfies the old width constraint and
    the old margin constraints in \eqref{eq:Q}.

    At a scale halving, $X_t$, $z_t$ and $\A_t$ stay fixed.
    Replacing $\delta_t$ by $\delta_t/2$ only relaxes the width constraint,
    so $Q_t\subseteq Q_{t+1}$. Conversely, the new width constraint gives
    $w_{X_t}(q)\le1$ and $(\delta_t/2)\norm q\le1$, so $W_t(q/2)\le1$.
    The margins of $q/2$ are at least $-1/2$. Thus $q/2\in Q_t$.

    At a primal cut, $\delta_{t+1}=\delta_t$ but both the primal search region $X_t$ and its center $z_t$ may change.
    The width bound in Corollary~\ref{cor:primal-cut} gives
    \[
        w_{X_t}(q)\le(d/\beta)w_{X_{t+1}}(q)\le d/\beta,
        \qquad \delta_t\norm q\le1.
    \]
    Hence $W_t(q)\le d/\beta$. The same width bound also controls the change
    in the margins, since both $z_t$ and $z_{t+1}$ belong to $X_t$.
    Every old atom $a\in\A_t$ still belongs to $\A_{t+1}$, so
    \[
        \ip q{a-z_t}
        =\ip q{a-z_{t+1}}+\ip q{z_{t+1}-z_t}
        \ge-1-w_{X_t}(q)\ge-1-d/\beta.
    \]
    Dividing $q$ by $1+d/\beta$ therefore restores both the width bound
    and the margin required in $Q_t$.
\end{proof}

Write $V_t=\vol(Q_t)$. Each $Q_t$ contains a neighborhood of the origin
and is bounded by $\delta_t\norm q\le1$, so $0<V_t<\infty$.
Scaling a set by $c>0$ multiplies its volume by $c^d$. Applying this to
the inclusions in \eqref{eq:growth} gives
\[
    \log\frac{V_{\underline t_{i+1}}}{V_{\overline t_i}}
    \le
    \begin{cases}
        d\log 2 & \text{at a scale halving},\\
        d\log(1+d/\beta) & \text{at a primal cut}.
    \end{cases}
\]
Thus we have bounded the change in volume from $\underline t_i$ to $\overline t_i$ at each block boundary.
Next we relate the number of LMO calls within each block to the decrease in volume during the block.

\begin{lemma}\label{lem:amort}
    With the block notation above, the total number $N=\sum_{i=1}^k n_i$
    of LMO calls in the first $T$ completed iterations satisfies
    \begin{equation}\label{eq:N}
        (N-k)\log\frac{1}{1-\beta}
        \le d\left(k\log\frac4\alpha+\log(4\sqrt d)
              +J\log(1+d/\beta)+H_\delta\log2\right).
    \end{equation}
\end{lemma}
\begin{proof}
    We first bound how far $V_t$ can fall below $V_0$.
    The initial box $X_0=x_0+[-2D,2D]^d$ has diameter $4D\sqrt d$.
    It contains $X_t$ and also every atom, since $\A_t\subseteq C$ and
    $\diam C\le D$ with $x_0\in C$. Thus Cauchy--Schwarz gives
    \[
        w_{X_t}(q)\le4D\sqrt d\,\norm q,\qquad
        \ip q{a-z_t}\ge-4D\sqrt d\,\norm q\quad(a\in\A_t).
    \]
    Since $\delta_t\le D$, we also have $W_t(q)\le4D\sqrt d\,\norm q$.
    Hence every $q$ with $\norm q\le 1/(4D\sqrt d)$ satisfies both constraints
    of $Q_t$. Conversely, $q\in Q_0$ implies $D\norm q\le W_0(q)\le1$.
    We obtain
    \begin{equation}\label{eq:sandwich}
        (4D\sqrt d)^{-1}\B\subseteq Q_t\quad(0\le t\le T),
        \qquad Q_0\subseteq D^{-1}\B.
    \end{equation}
    Comparing the two balls in \eqref{eq:sandwich} gives $V_0/V_T\le(4\sqrt d)^d$.

    To relate $V_t$ to the number of calls, consider a state $t$ just before
    an LMO call. The witness $\widetilde p$ from \eqref{eq:far} has margin
    at least $\alpha$ at every atom, whereas $P_t$ requires only $\alpha/2$.
    We use this extra margin to fit a scaled copy of $Q_t$ inside $P_t$.
    Set $\tau=\alpha/4$ and take any $q\in Q_t$.
    The direction $q'=(1-\tau)\widetilde p+\tau q$ satisfies $W_t(q')\le1$
    by convexity of $W_t$. Since $q$ has margin at least $-1$ at each $a\in\A_t$,
    \[
        \ip{q'}{a-z_t}
        \ge (1-\tau)\alpha-\tau
        =\alpha-\tau(1+\alpha)
        \ge\alpha-2\tau=\alpha/2,
    \]
    where we used $\alpha\le1$. Hence $q'\in P_t$. The map $q\mapsto q'$
    scales volume by $\tau^d$, and $P_t\subseteq Q_t$ by the margin constraints.
    Consequently
    \begin{equation}\label{eq:homothety}
        (1-\tau)\widetilde p+\tau Q_t\subseteq P_t\subseteq Q_t,
        \qquad \tau^d V_t\le\vol(P_t)\le V_t.
    \end{equation}
    In particular, $P_t$ has positive volume whenever the algorithm needs its center.

    Fix a block $\mathcal I_i$ with $n_i\ge1$.
    The first $n_i-1$ calls must fail the support test, since a success ends
    the block. To see how much each failure removes, let $p=\cen(P_t)$ be
    the queried direction and $a$ the returned atom.
    By \eqref{eq:dircut}, every surviving direction $q\in P_{t+1}$ satisfies
    \[
        \ip q{a-z_t}\ge\alpha/2>\ip p{a-z_t}.
    \]
    If $a\ne z_t$, the discarded halfspace $\{q:\ip{q-p}{a-z_t}\le0\}$
    has boundary through $p$ and therefore contains at least a fraction
    $\beta$ of $P_t$ by depth. If $a=z_t$, no direction survives.
    In either case $\vol(P_{t+1})\le(1-\beta)\vol(P_t)$.

    The last LMO call may empty the search region or trigger a rebuild.
    We therefore apply \eqref{eq:homothety} just before this call, at
    $\underline t_i+n_i-1$. At this point $P_t$ has already undergone
    $n_i-1$ volume reductions. Since $Q_t$ can only shrink up to the last
    state $\overline t_i$ of the block, we obtain
    \[
    \begin{aligned}
        \tau^d V_{\overline t_i}
        &\le \tau^d V_{\underline t_i+n_i-1}
         \le \vol(P_{\underline t_i+n_i-1})\\
        &\le (1-\beta)^{n_i-1}\vol(P_{\underline t_i})
         \le (1-\beta)^{n_i-1}V_{\underline t_i}.
    \end{aligned}
    \]
    Taking logarithms and using $\tau=\alpha/4$ gives
    \begin{equation}\label{eq:block}
        (n_i-1)\log\frac1{1-\beta}
        \le d\log\frac4\alpha+\log\frac{V_{\underline t_i}}{V_{\overline t_i}}.
    \end{equation}
    If $n_i=0$, then $\underline t_i=\overline t_i$.
    The log ratio vanishes and the left-hand side is negative, so
    \eqref{eq:block} holds for these blocks as well.

    Summing \eqref{eq:block} over all $k$ blocks and using
    $\sum_{i=1}^k(n_i-1)=N-k$ gives
    \begin{equation}
        \label{eq:N-block}
        (N-k)\log\frac1{1-\beta}
        \le kd\log\frac4\alpha+
        \sum_{i=1}^k\log\frac{V_{\underline t_i}}{V_{\overline t_i}}.
    \end{equation}
    The sum on the right measures the decrease in log volume within the blocks.
    To recover the net decrease from state $0$ to state $T$, we must also
    include the transition from $\overline t_i$ to $\underline t_{i+1}$ at
    each block boundary. Pairing each of the first $k-1$ blocks with the
    transition that follows it gives
    \[
    \begin{aligned}
        &\sum_{i=1}^{k-1}\left(
            \log\frac{V_{\underline t_i}}{V_{\overline t_i}}
            +\log\frac{V_{\overline t_i}}{V_{\underline t_{i+1}}}
        \right)
        +\log\frac{V_{\underline t_k}}{V_{\overline t_k}}\\
        &\qquad=\sum_{i=1}^{k-1}
            \bigl(\log V_{\underline t_i}-\log V_{\underline t_{i+1}}\bigr)
            +\log V_{\underline t_k}-\log V_{\overline t_k}\\
        &\qquad=\log V_{\underline t_1}-\log V_{\overline t_k}
        =\log\frac{V_0}{V_T}.
    \end{aligned}
    \]
    Moving the boundary terms to the other side reverses their ratios.
    Thus the decrease in log volume within the blocks equals the net decrease
    plus the signed changes at the block boundaries,
    \[
        \underbrace{\sum_{i=1}^k\log\frac{V_{\underline t_i}}{V_{\overline t_i}}}
            _{\text{decrease within blocks}}
        =
        \underbrace{\log\frac{V_0}{V_T}}_{\text{net decrease}}
        +
        \underbrace{\sum_{i=1}^{k-1}\log\frac{V_{\underline t_{i+1}}}{V_{\overline t_i}}}
            _{\text{changes at block boundaries}}.
    \]
    The first term on the right is at most $d\log(4\sqrt d)$ by \eqref{eq:sandwich}.
    Applying \Lem{lem:rebuild} at the $J$ primal cuts and $H_\delta$ scale
    halvings bounds the second term by $dJ\log(1+d/\beta)+dH_\delta\log2$.
    Substituting both bounds into \eqref{eq:N-block} proves \eqref{eq:N}.
\end{proof}

Since $J+H_\delta=k-1$, dividing \eqref{eq:N} by $k$ shows that for fixed
$\beta$ the average number of LMO calls per block is $O(d\log(2d))$,
independently of $\eps$.

For the inexact archive test of Appendix~\ref{app:test}, the witness has
margin at least $3\alpha/4$. Taking $\tau=\alpha/8$ in \eqref{eq:homothety}
still gives the required margin, since $(1-\tau)3\alpha/4-\tau\ge\alpha/2$.
The rest of the argument applies unchanged, with $\log(8/\alpha)$ in place
of $\log(4/\alpha)$ in \eqref{eq:block} and \eqref{eq:N}.

\subsection{Combining the oracle counts}

\begin{proof}[Proof of \Thm{thm:main}]
    We first verify that the algorithm returns a feasible point with the
    claimed accuracy whenever it stops. We then bound the number of calls
    it can make while the certificate gap exceeds $\eps$.

    The archive starts with $x_0\in C$ and grows only by LMO answers in $C$.
    By convexity, every first-order query in \eqref{eq:near} is therefore
    a feasible convex combination of $x_0$ and LMO answers.
    If the oracle returns $g=0$ at such a point $x$, \eqref{eq:fo} gives
    $f(y)\ge f(x)$ for every $y\in C$, so the algorithm can return $(x,0)$.

    For the stopping test based on $\Delta_t$, fix any minimizer $x^\star$.
    The diameter bound gives $\norm{x^\star-x_0}\le D$, and every LMO record
    $(p_j,s_j)$ satisfies $\ip{p_j}{x^\star-s_j}\ge0$ by optimality of $s_j$.
    Thus $x^\star\in\OO_t$ by \eqref{eq:outer}. Evaluating the affine models
    at this point and using \eqref{eq:fo} gives
    \[
        \min_{y\in\OO_t}\max_{i\in\mathcal F_t}
        \{f_i+\ip{g_i}{y-x_i}\}
        \le \max_{i\in\mathcal F_t}\{f_i+\ip{g_i}{x^\star-x_i}\}
        \le f^\star.
    \]
    The initial query also gives
    $f_0-D\norm{g_0}\le f_0+\ip{g_0}{x^\star-x_0}\le f^\star$.
    Both terms defining $B_t$ in \eqref{eq:cert} are therefore lower bounds
    on $f^\star$. Since $\widehat x_t$ attains the best recorded value $U_t$,
    \[
        f(\widehat x_t)-f^\star=U_t-f^\star\le U_t-B_t=\Delta_t.
    \]
    This proves the certificate whenever $\Delta_t\le\eps$, including at $t=0$.

    We next check that the algorithm can continue whenever $\Delta_t>\eps$.
    The primal region $X_t$ retains every minimizer. Indeed, $x^\star\in X_0$
    by the diameter bound. For an objective cut at $x$, the subgradient
    inequality gives $\ip g{x^\star-x}\le f^\star-f(x)\le0$.
    With $u=g/\norm g$ and $\eta=\ip u{x-z_t}$, it follows that
    \[
        \ip u{x^\star-z_t}
        =\ip u{x^\star-x}+\eta\le\eta\le\max(0,\eta),
    \]
    so $x^\star$ satisfies \eqref{eq:objcut}. For a support cut, LMO
    optimality and the successful support test give
    \[
        \ip p{x^\star-z_t}\ge\ip p{s-z_t}\ge\alpha/2>0,
    \]
    as required by \eqref{eq:supcut}. All other updates leave $X_t$ unchanged.

    The initial box has positive volume. By Corollary~\ref{cor:primal-cut},
    each primal cut satisfies $\vol(X_{t+1})\ge\beta\vol(X_t)$.
    Thus $X_t$ has positive volume and admits a center $z_t$ at every state.
    By \Lem{lem:test}, the archive test supplies either a feasible query or
    a direction satisfying \eqref{eq:far}. In the latter case,
    \eqref{eq:sandwich} and \eqref{eq:homothety} give
    $\vol(P_t)\ge(\alpha/4)^d\vol(Q_t)>0$, so we can also choose the center
    of $P_t$ needed for the LMO call.

    To prove termination, consider any state $T$ at which the algorithm is
    about to start another iteration. We count the calls up to this state,
    leaving the next call aside because it may close the gap.
    Since $\Delta_T>\eps$, the radius parameter in Corollary~\ref{cor:primal-counts}
    satisfies $r=\Delta_T/(4G)>\eps/(4G)$.
    Substituting this lower bound and $\alpha=\beta/(2d^2)$ into \eqref{eq:J}
    bounds the numbers of primal cuts and scale halvings in the first $T$ iterations by
    \[
        J\le\frac{d}{-\log(1-\beta/2)}
            \log\frac{32d^{5/2}DG}{\beta\eps},
        \qquad H_\delta\le\log_2\frac{4DG}{\eps}.
    \]
    Hence the number of blocks satisfies
    \[
        k=1+J+H_\delta\le K
        \defeq 1+\frac{d}{-\log(1-\beta/2)}
            \log\frac{32d^{5/2}DG}{\beta\eps}
            +\log_2\frac{4DG}{\eps}.
    \]

    Let $F_T$ and $N_T$ count the first-order and LMO calls up to state $T$,
    including the initial evaluation in $F_T$. Each subsequent first-order
    call in these $T$ iterations either makes an objective cut or halves the
    scale, since a zero subgradient would already have ended the run.
    Each such call therefore ends a block. A support cut also ends a block
    but uses an LMO call, so
    \[
        F_T\le 1+J+H_\delta=k\le K.
    \]
    For the LMO calls, we use \Lem{lem:amort}. Since $2\le1+d/\beta$ and
    $J+H_\delta=k-1$, the two contributions from block boundaries satisfy
    \[
        J\log(1+d/\beta)+H_\delta\log 2\le(k-1)\log(1+d/\beta).
    \]
    Solving \eqref{eq:N} for the number $N_T$ of LMO calls and using $k\le K$ gives
    \[
        N_T\le M\defeq K+\frac{d}{-\log(1-\beta)}
        \left(K\log\frac4\alpha+\log(4\sqrt d)+(K-1)\log(1+d/\beta)\right).
    \]

    The algorithm makes one initial call and exactly one external call per
    iteration. Thus every state $T$ at which the loop continues satisfies
    \[
        T+1=F_T+N_T\le K+M.
    \]
    Since $K$ and $M$ are independent of $T$, the loop cannot continue
    indefinitely.

    If $\Delta_0\le\eps$, the initial evaluation suffices. Otherwise take
    $T$ to be the last state with $\Delta_T>\eps$. The final iteration makes
    exactly one more call, either a first-order call or an LMO call.
    In either case the algorithm uses at most $K+1$ first-order calls and
    $M+1$ LMO calls in total. These bounds also cover termination at initialization.

    For fixed $\beta$, we have $K=O(d\log(2dDG/\eps))$.
    Since $\alpha=\beta/(2d^2)$, the three logarithms
    $\log(4/\alpha)$, $\log(4\sqrt d)$ and $\log(1+d/\beta)$ in the bound
    for $M$ are all $O(\log(2d))$. Hence
    \[
        M+1=O\bigl(Kd\log(2d)\bigr)
        =O\!\left(d^2\log(2d)\log\frac{2dDG}{\eps}\right),
    \]
    which together with the first-order bound gives \eqref{eq:counts}.
    Finally, $G$ enters only the analysis, and the algorithm uses $\eps$
    only in the stopping test. Neither parameter is needed to choose a query.
\end{proof}

\end{document}